\documentclass[preprint,12pt]{elsarticle}
\usepackage{lmodern}
\usepackage{amsmath,amssymb,amsthm}
\usepackage{tikz}
\usepackage[hidelinks]{hyperref}

\newtheorem{theorem}{Theorem}
\newtheorem{corollary}[theorem]{Corollary}
\newtheorem{lemma}[theorem]{Lemma}
\newtheorem{proposition}[theorem]{Proposition}
\theoremstyle{definition}
\newtheorem{definition}[theorem]{Definition}
\newtheorem{remark}[theorem]{Remark}
\newtheorem{convention}[theorem]{Convention}

\newcommand{\R}{\mathbb{R}}

\newcommand{\bd}{\partial}
\newcommand{\inter}{\operatorname{int}}
\newcommand{\cl}{\operatorname{cl}}

\newcommand{\T}{\mathbb{T}}

\begin{document}

\begin{frontmatter}

\title{Regular polygons with at least five sides cannot be cut into two pieces that form a rectangle}

\author[cor,ren]{Gergely Kiss}
\ead{kigergo57@gmail.com}
\author[sze,sze2]{Zsolt L\'angi}
\ead{zlangi@server.math.u-szeged.hu}
\author[cry]{Bal\'azs Pej\'o}
\ead{pejo@crysys.hu}
\affiliation[cor]{organization={Corvinus University of Budapest}, city={Budapest}, country={Hungary}}
\affiliation[ren]{organization={HUN-REN Alfr\'ed R\'enyi Institute of Mathematics}, city={Budapest}, country={Hungary}}
\affiliation[sze]{organization={Bolyai Institute, University of Szeged}, city={Szeged}, country={Hungary}}
\affiliation[sze2]{organization={Institute of Computer Science, University of Duna\'ujv\'aros}, city={Duna\'ujv\'aros}, country={Hungary}}
\affiliation[cry]{organization={CrySyS Lab, Budapest University of Technology and Economics}, city={Budapest}, country={Hungary}}

\begin{abstract}
Sloane and Theobald asked whether a regular hexagon can be cut into two pieces that can be rearranged, after possibly turning over, into a rectangle. Answering this question we prove that for $n\ge5$ a regular $n$-gon cannot be cut into two pieces that can be rearranged into a rectangle, where a piece is the closure of a connected open set and its boundary is assumed to be locally connected; this assumption holds whenever the boundary consists of finitely many arcs and simple Jordan curves. The cuts may be curved and the pieces may have holes.
\end{abstract}


\end{frontmatter}

\section{Introduction}

The investigation of possible dissections of geometric objects under some constraints, going back at least to the Babylonian Dissection Diagrams created cc. 1800–1600 B.C., has been in the focus of mathematical research throughout the last 200 years. Without completeness, we list a few of such problems.

In 1970, Monsky \cite{M70} showed that a square cannot be dissected into an odd number of triangles of equal areas. In a series of papers this problem, and result, was generalized for other figures and dimensions (see \cite{S89, K89, KS90}).
Brooks, Smith, Stone and Tutte \cite{BSST40} examined the problem of dissecting a rectangle into squares of different sizes.
In \cite{KKU00}, the authors consider the problem of finding the minimum number of cuts to dissect a regular $m$-gon into a regular $n$-gon of the same area.
For more information on related questions, see \cite{GR95}.

Monohedral tilings, i.e. dissections in which the pieces are congruent to a given set, called \emph{prototile}, are also investigated in many papers. In particular, Maltby \cite{Maltby} proved in 1994 that a square cannot be dissected into three non-rectangular congruent topological discs. In the same vein, Yuan, C. Zamfirescu and T. Zamfirescu \cite{Zamfirescu} proved, answering a question of Danzer, that in any monohedral tiling of a square by five convex tiles, the prototile is a rectangle, and conjectured that the same holds if the number of tiles is an odd prime. This question has been recently answered in \cite{RRW2020} in the special case that the prototile is a $q$-gon with $q \geq 6$ or it is a right-angled trapezoid, and a computer-assisted proof has been given in \cite{MR2021} for seven or nine tiles.
The fact that a circular disk can only be dissected into three congruent Jordan regions in a rotationally symmetric way is proved in the paper \cite{KLV2020}. Similar problems for regular polygons, and for convex disks with smooth boundaries, are investigated in the papers \cite{BL} and \cite{NV2023}, respectively.

A classical result, the Bolyai--Gerwien theorem, states that a polygon
can be cut into finitely many polygonal pieces that can be reassembled
into any other polygon of the same area.
Since then, many authors have studied dissections of polygons
and equidecompositions between polygons using polygonal pieces,
often under additional restrictions on the allowed motions or
edge directions; see, for example,~\cite{HG51,KP16,E25,KL25}.
For the general theory of equidecomposability, see Boltianskii's
monograph~\cite{B78} and McMullen's survey~\cite{M93}; for geometric constructions and historical
background, see Frederickson's book~\cite{F97}.
More generally, one may allow curved cuts, so that the pieces
need not themselves be polygons.
A natural question is to determine the minimum number of pieces
needed in a given dissection problem. Sloane and Theobald \cite{ST} study the least number $r(n)$ of pieces into which a regular $n$-gon can be cut so that the pieces can be rearranged into a rectangle of any proportions. This is sequence A362939 of the OEIS \cite{OEIS}. They state their convention as follows: \emph{``Two polygons are said to be equidecomposable if one can be cut into a finite number of pieces that can be rearranged to form the other. Pieces may be turned over, and the cuts must be along simple plane curves.''} The OEIS entry also allows turning over, and asks that the pieces be bounded by simple curves so that non-measurable sets do not arise \cite{OEIS}. Pieces need not be topological discs: \cite[Section~13, Fig.~56]{ST} shows a two-piece dissection made by a single circular cut, in which the outer piece is ring-shaped and surrounds the inner one.

\begin{figure}[ht]
\centering
\begin{tikzpicture}[scale=1.25,line join=round]
\def\h{0.8660254}
\fill[gray!12] (0,0)--(1,0)--(0.5,\h)--(0,\h)--cycle;
\fill[gray!32] (-1,0)--(0,0)--(0,\h)--(-0.5,\h)--cycle;
\fill[gray!55] (-1,0)--(1,0)--(0.5,-\h)--(-0.5,-\h)--cycle;
\draw[thick] (1,0)--(0.5,\h)--(-0.5,\h)--(-1,0)--(-0.5,-\h)--(0.5,-\h)--cycle;
\draw (-1,0)--(1,0) (0,0)--(0,\h);
\node at (0.4,0.38) {$A$}; \node at (-0.4,0.38) {$B$}; \node at (0,-0.43) {$C$};
\begin{scope}[xshift=2.2cm,yshift=-0.43cm]
\fill[gray!12] (0,0)--(1,0)--(0.5,\h)--(0,\h)--cycle;
\fill[gray!32] (2,0)--(3,0)--(3,\h)--(2.5,\h)--cycle;
\fill[gray!55] (0.5,\h)--(2.5,\h)--(2,0)--(1,0)--cycle;
\draw[thick] (0,0) rectangle (3,\h);
\draw (1,0)--(0.5,\h) (2,0)--(2.5,\h);
\node at (0.4,0.38) {$A$}; \node at (2.6,0.38) {$B$}; \node at (1.5,0.45) {$C$};
\end{scope}
\end{tikzpicture}
\caption{A three-piece dissection of the regular hexagon of side $1$ into a $3\times\sqrt3/2$ rectangle by translations. The cuts run along a long diagonal and along half of the perpendicular axis; \cite[Fig.~3]{ST} shows a different three-piece dissection.}
\label{fig:three}
\end{figure}
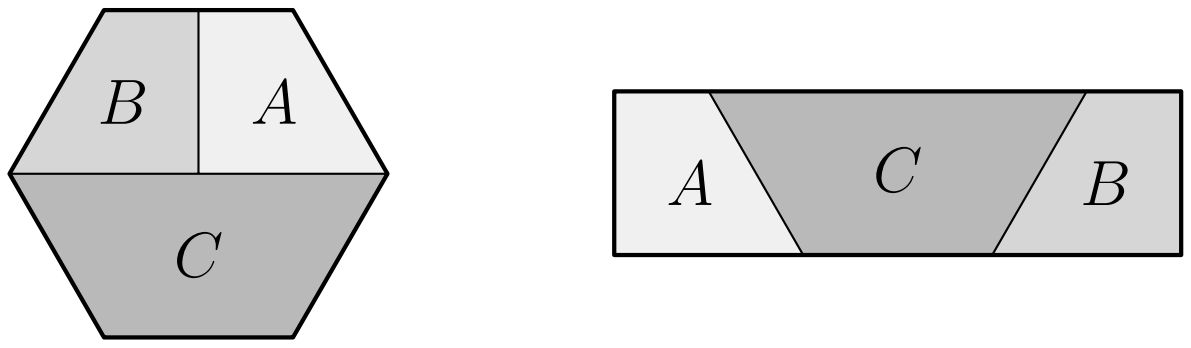

Sloane and Theobald \cite{ST} determine $r(3)=2$ and $r(4)=1$ exactly. The OEIS entry lists conjectured values for $3\le n\le16$, each attained by a known dissection, among them $4$ for $n=5$, $3$ for $n=6$ and $5$ for $n=7$. For the hexagon, Figure~\ref{fig:three} shows $r(6)\le3$, and Sloane and Theobald ask: \emph{``(Surely it should be possible to prove that no two-piece dissection of a regular hexagon into a rectangle is possible?)''} They observe that nontrivial lower bounds are hard to obtain, and the lower bounds in the literature they cite concern polygonal cuts or glass cuts \cite[Remark~1.7]{ST}. Kranakis, Krizanc and Urrutia \cite{KKU00} prove that any polygonal dissection of a convex $n$-gon into a square of the same area needs at least $\lceil n/4\rceil$ pieces. There a piece is a simple polygon and the target is a square; for $n=6$ the bound is $2$. Demaine, Kamata and Uehara \cite{DKU} prove that an equilateral triangle and a square have no common dissection into three or fewer polygonal pieces moved by translations and rotations. Independently, Kish \cite{Kish} has posted an AI-generated preprint, not refereed, that claims a proof that for $n\ge5$ no regular $n$-gon has a two-piece dissection into a rectangle when both pieces have polygonal boundaries; there a piece is the closure of its interior and may be disconnected or pinched, and the case of curved cuts is left open. The two results overlap without either containing the other: Theorem~\ref{thm:main} allows curved cuts, but requires each piece to have a connected interior and a locally connected boundary. In a sequel \cite{Kish2}, Kish reports that a regular hexagon cannot be cut into three simple polygons with at most eight reflex corners in total that can be rearranged into a square. Three further records of December 2026, unrefereed and produced with AI, concern a square target. One \cite{DE26} claims, besides its main result, that a regular pentagon cannot be reassembled into a square from two measurable pieces. A Lean file \cite{OMA26} states that for $n=3$ and for every $n\ge5$ a regular $n$-gon is not the union of two sets with disjoint interiors that two isometries carry onto two sets whose union is the square of the same area, with no further condition on the sets. A third \cite{Ka26} claims that two regular polygons that are not congruent have no common dissection into three or fewer polygonal pieces with connected interiors. If the second holds, the case of a square in Theorem~\ref{thm:main} follows from it without the conditions on the pieces. For rectangles that are not squares we know of no other lower bound that applies when curved cuts and turning over are allowed.

The concepts in Theorem~\ref{thm:main} are defined in Section~\ref{sec:def}.

\begin{theorem}\label{thm:main}
Let $n\ge 5$ and let $H$ be a regular $n$-gon. There do not exist a rectangle $R$, pieces $P,Q$ with locally connected boundaries forming a dissection of $H$, and isometries $g,h$ of the plane (orientation-reversing ones allowed) such that $g(P),h(Q)$ form a dissection of $R$.
\end{theorem}

\begin{corollary}\label{cor}
With pieces understood as in Convention~\ref{conv} (Section~\ref{sec:def}), $r(6)=3$ and $r(n)\ge 3$ for every $n\ge 5$.
\end{corollary}

\begin{proof}
A regular $n$-gon with $n\ge 5$ is not a rectangle, so $r(n)\ge 2$, and Theorem~\ref{thm:main} excludes $r(n)=2$. Figure~\ref{fig:three} gives $r(6)\le 3$.
\end{proof}

Convention~\ref{conv} is narrower than the convention of \cite{ST,OEIS}: it excludes pieces whose interior is disconnected, including two regions joined at a single point, and pieces whose boundary is not locally connected (Remark~\ref{rem:open}). The corollary is proved for this class of pieces.

In Theorem~\ref{thm:main} the cuts may be curved and non-rectifiable and may pass through vertices, and the pieces may have holes; Remark~\ref{rem:open} lists the cases that the theorem does not cover.

\emph{Idea of the proof.} If one piece has a hole, that is, if its complement is disconnected, then the other piece fills the hole exactly, both in the polygon and in the rectangle, and it follows that the rectangle is congruent to the polygon (Lemma~\ref{lem:H}). If neither piece has a hole, each piece is a closed Jordan domain, a Jordan curve together with its inside (Lemma~\ref{lem:D}); this is where the local connectedness of the boundaries is used. Two closed Jordan domains that dissect a compact convex set meet in an arc that touches the boundary of the set only at its two endpoints (Lemma~\ref{lem:arc}). Near a vertex of the polygon that does not lie on this arc, one piece coincides with the polygon, so it has a corner of the obtuse interior angle $t$ of the polygon. After the rearrangement such a corner cannot sit at a corner of the rectangle, since $t>\pi/2$. If it lies inside the rectangle, the other piece has a reflex corner there (see Definition~\ref{def}), and moving that piece back produces another corner of angle $t$ of the first piece inside the polygon (Lemma~\ref{lem:corner}). Following these corners gives chains, which are finite, and two chains of the same piece are disjoint; each chain ends at a point that the rearrangement carries to one of the two endpoints of the arc in which the rearranged pieces meet. Each endpoint receives at most one chain: chains of the same piece end at different points, and a chain of one piece and a chain of the other piece cannot both end at the same endpoint, because two obtuse angles do not fit into a straight angle. At least $n-2\ge3$ vertices start a chain, and there are only two endpoints (Proposition~\ref{prop:discs}).

\section{Definitions and conventions}\label{sec:def}

For $x\in\R^2$ and $r>0$, $B(x,r)$ is the open disc of radius $r$ centred at $x$. For a set $X\subset\R^2$, $\inter X$, $\cl X$ and $\bd X$ denote its interior, closure and boundary. Two sets $X,Y$ \emph{coincide near} $x$ if $X\cap B(x,r)=Y\cap B(x,r)$ for some $r>0$.

\begin{definition}\label{def}
We define the following.
\begin{enumerate}
\item[(a)] A \emph{piece} is a compact set $X\subset\R^2$ such that $X=\cl(\inter X)$ and $\inter X$ is nonempty and connected.
\item[(b)] Two pieces $P,Q$ form a \emph{dissection} of a set $K$ if $P\cup Q=K$ and $\inter P\cap\inter Q=\emptyset$.
\item[(c)] An \emph{isometry} is a distance-preserving map of $\R^2$ onto itself; orientation-reversing isometries (``turning over'') are allowed.
\item[(d)] For $0<t<\pi$, a \emph{closed $t$-sector at $x$} is a set $\{x+\lambda(\cos\theta,\sin\theta):\lambda\ge 0,\ \alpha\le\theta\le\alpha+t\}$ (angles in radians). The closure of its complement is a \emph{closed reflex sector} at $x$, of opening $2\pi-t$.
\item[(e)] A point $x$ is a \emph{full corner of angle $t$} of a closed set $X$ if $X$ coincides near $x$ with a closed $t$-sector at $x$. Thus the two sides of the corner are straight near $x$, and the piece occupies the entire sector between them.
\item[(f)] A \emph{closed Jordan domain} is the union of a Jordan curve $J$ and its inner domain.
\end{enumerate}
\end{definition}

An isometric image of a piece is a piece. A closed $t$-sector is convex, and a closed reflex sector at $x$ is contained in no closed half-plane whose boundary line passes through $x$. By the Jordan curve theorem every point of a Jordan curve $J$ is in the closure of both complementary domains of $J$, so a closed Jordan domain is a piece; its complement is the outer domain of $J$, which is connected and unbounded.

We read the convention of \cite{ST,OEIS} as follows; this reading restricts it (Remark~\ref{rem:open}).

\begin{convention}\label{conv}
A \emph{$k$-piece dissection} of $K$ into $K'$ consists of pieces $P_1,\dots,P_k$ with pairwise disjoint interiors and union $K$, and isometries $g_1,\dots,g_k$ such that the $g_i(P_i)$ have pairwise disjoint interiors and union $K'$, where each $\bd P_i$ is locally connected. This includes every piece whose boundary is a finite union of arcs (i.e. subsets homeomorphic to the interval $[0,1]$) and simple closed curves (Lemma~\ref{lem:lc}).
\end{convention}

\begin{lemma}\label{lem:F}
If $P,Q$ have disjoint interiors and $Q=\cl(\inter Q)$, then $(\inter P)\cap Q=\emptyset$.
\end{lemma}

\begin{proof}
If $z\in(\inter P)\cap Q$, then $z\in\cl(\inter Q)$, so the open set $\inter P$ meets $\inter Q$.
\end{proof}

\begin{lemma}\label{lem:lc}
A finite union $Y=Y_1\cup\dots\cup Y_m$ of closed, locally connected subsets of $\R^2$ is locally connected. In particular a finite union of arcs and simple closed curves is locally connected.
\end{lemma}

The proof is given in \ref{app}.

\section{Reduction to closed Jordan domains}

The first lemma treats a piece $P$ whose complement is disconnected, for instance an annulus around the other piece; it does not use local connectedness.

\begin{lemma}\label{lem:H}
Let $K,K'$ be compact sets with connected complements. Let $P,Q$ be pieces forming a dissection of $K$, and $g,h$ isometries such that $g(P),h(Q)$ form a dissection of $K'$. If $\R^2\setminus P$ is not connected, then $K'=g(K)$.
\end{lemma}

\begin{proof}
Let $U$ be a bounded component of $\R^2\setminus P$. The set $\R^2\setminus K$ is connected, unbounded and disjoint from $P$, so it lies in the unbounded component of $\R^2\setminus P$; hence $U\subset K\setminus P\subset Q$, and since $U$ is open, $U\subset\inter Q$. By Lemma~\ref{lem:F} (with the roles of $P$ and $Q$ exchanged), $(\inter Q) \cap P=\emptyset$. So $\inter Q$ is a connected subset of $\R^2\setminus P$ that meets $U$, whence $\inter Q\subset U$. Thus $\inter Q=U$. Now $g(U)$ is a bounded component of $\R^2\setminus g(P)$, and the same argument applied to $K'$ and the pieces $g(P),h(Q)$ gives $\inter h(Q)=g(U)=g(\inter Q)$. Since $h(\inter Q)=\inter h(Q)$, taking closures gives $h(Q)=g(Q)$. Thus the relative position of the two pieces is unchanged, and $K'=g(P)\cup g(Q)=g(K)$.
\end{proof}

For the case without holes, we use the following theorem of Torhorst~\cite{Tor}; see also~\cite[Theorem~3.1]{JLL}, 
where a {\it cut point} is a point whose removal disconnects the set.
\begin{theorem}[Torhorst]\label{thm:Tor} If a compact, connected and locally connected set
$M\subset\R^2$ has more than one point and no cut point,
then the boundary of each connected component of
$\R^2\setminus M$ is a Jordan curve.
\end{theorem}




\begin{lemma}\label{lem:D}
Let $X$ be a piece such that $\R^2\setminus X$ is connected and $\bd X$ is locally connected. Then $X$ is a closed Jordan domain.
\end{lemma}

\begin{proof}
We first show that $X$ is locally connected.
This is immediate at interior points.
Let $p\in\bd X$ and $\varepsilon>0$.
Choose a connected neighborhood $C$ of $p$ in $\bd X$,
contained in $B(p,\varepsilon)$, and choose $0<\delta<\varepsilon$
such that
\[
\bd X\cap B(p,\delta)\subset C.
\]
Fix a point $q\in B(p,\delta)\setminus X$.
For each $z\in X\cap B(p,\delta)$, follow the segment from $z$
towards $q$ until its first meeting with $\bd X$.
This initial segment lies in $X\cap B(p,\delta)$ and meets $C$.
The union of $C$ with all these segments is therefore a connected
neighborhood of $p$ in $X$, contained in $B(p,\varepsilon)$.
This proves local connectedness at $p$.
We show that $X$ has no cut point.
Indeed, for every $p\in X$, the set
$\inter X\setminus\{p\}$ is connected and its closure is $X$.
Since $X\setminus\{p\}$ lies between this connected set and its
closure, it is connected.

Now we can apply Theorem \ref{thm:Tor} to $X$ and its connected
complement $W=\R^2\setminus X$.
It follows that $J=\bd W=\bd X$ is a Jordan curve.
Since $W$ is connected and unbounded, it lies in the outer domain
of $J$. Moreover, $W$ is both open and closed in that domain,
because $\bd W=J$, so it equals the outer domain.
Consequently, $X$ is the closed Jordan domain bounded by $J$.
\end{proof}

\section{Two closed Jordan domains}

The next lemma states that compact, convex sets satisfy the unicoherence property; its proof is given in \ref{app}.

\begin{lemma}\label{lem:J}
Let $D\subset\R^2$ be compact and convex, and let $A,B$ be closed connected sets with $A\cup B=D$. Then $A\cap B$ is connected.
\end{lemma}

Note that a convex disk is a planar, compact, convex set with nonempty interior.
Lemma~\ref{lem:arc} describes the topological structure of a dissection of a convex disk into two Jordan regions. We remark that the same problem with three pieces is solved in \cite[Lemma 3]{BL}.

\begin{lemma}\label{lem:arc}
Let $D$ be a convex disk, and let $A,B$ be closed Jordan domains forming a dissection of $D$. Then $A\cap B$ is an arc whose endpoints lie on $\bd D$ and whose other points lie in $\inter D$.
\end{lemma}

\begin{proof}

Let $a=A\cap B$.
By Lemma~\ref{lem:F}, we have $a\subset\bd A\cap\bd B$.
The set $a$ is nonempty because $D$ is connected, and it is connected
by Lemma~\ref{lem:J}.
It is a proper subset of $\bd A$.
Indeed, if $\bd A\subset B$, then the connected, unbounded complement
of $B$ would lie in the outer domain of $\bd A$.
This would imply $\inter A\subset B$, and hence
$\inter A\subset\inter B$, a contradiction.

A nonempty compact connected proper subset of a Jordan curve is
either a point or an arc.
The first possibility cannot occur: if $a=\{p\}$, then the disjoint,
nonempty, relatively closed sets $A\setminus\{p\}$ and
$B\setminus\{p\}$ would disconnect $D\setminus\{p\}$.
But removing one point from a convex set with nonempty interior
does not disconnect it.
Thus $a$ is an arc.

Let $b_A=\cl(\bd A\setminus a)$ be the complementary boundary arc
of $A$, and define $b_B$ similarly.
Both have the same endpoints as $a$.
We claim that $b_A,b_B\subset\bd D$.
To see this for $b_A$, take $z\in\bd A\setminus a$.
If $z\in\inter D$, then a small disc around $z$ would lie in $D$
and miss the closed set $B$.
It would therefore lie in $A$, contradicting $z\in\bd A$.
Taking closures gives $b_A\subset\bd D$.
The argument for $b_B$ is the same.

The arcs $b_A$ and $b_B$ meet exactly at the endpoints of $a$.
Their union is therefore a Jordan curve contained in $\bd D$.
A Jordan curve contains no proper subset that is itself a Jordan
curve, so $b_A\cup b_B=\bd D$.
Hence the endpoints of $a$ lie on $\bd D$, and all its other points
lie in $\inter D$.
\end{proof}

\begin{lemma}\label{lem:iso}
If $x$ is a full corner of angle $t$ of a closed set $X$, then there is $r>0$ such that no point of $B(x,r)\setminus\{x\}$ is a full corner of $X$ of any angle in $(0,\pi)$.
\end{lemma}

\begin{proof}
Choose $r$ with $X\cap B(x,2r)=S\cap B(x,2r)$, where $S$ is a closed $t$-sector at $x$. For $z\in B(x,r)\setminus\{x\}$, $X$ coincides near $z$ with $S$, and $S$ coincides near $z$ with the whole plane, a closed half-plane bounded by a line through $z$, or the empty set. None of these coincides near $z$ with a closed $s$-sector at $z$ for $0<s<\pi$.
\end{proof}

\section{Proof of Theorem~\ref{thm:main}}

Throughout this section, $H$ is a regular $n$-gon, $n\ge5$, with interior angle $t=(n-2)\pi/n$, so $\pi/2<t<\pi$. Let $P,Q$ be closed Jordan domains forming a dissection of $H$, and $g,h$ isometries such that $P'=g(P)$, $Q'=h(Q)$ form a dissection of a rectangle $R$. Put $T=h^{-1}\circ g$. By Lemma~\ref{lem:arc}, $\gamma=P\cap Q$ is an arc with endpoints on $\bd H$ and all other points in $\inter H$, and $\eta=P'\cap Q'$ is an arc meeting $\bd R$ exactly in its two endpoints; let $E=\eta\cap\bd R$, so $|E|=2$. A vertex of $H$ lying in $\gamma$ is an endpoint of $\gamma$, so at most two vertices of $H$ lie in $\gamma$.

Lemma~\ref{lem:corner} shows that $g$ carries a full corner of $P$ of angle $t$ either to a point of $E$ or into $\inter R$, and in the second case $T$ carries it to a full corner of $P$ of angle $t$ in $\gamma\cap\inter H$. Proposition~\ref{prop:discs} follows these corners from the vertices of $H$ and counts where they end.

\begin{lemma}\label{lem:corner}
Let $x$ be a full corner of angle $t$ of $P$, and $x'=g(x)$. Then $x'$ is not a vertex of $R$, and exactly one of the following holds: (i) $x'\in\inter R$; then $y=T(x)$ lies in $\gamma\cap\inter H$ and is a full corner of angle $t$ of $P$; (ii) $x'\in E$. The same holds for $Q$, with $g,h,T$ replaced by $h,g,T^{-1}$.
\end{lemma}

\begin{proof}

The piece $P'$ coincides near $x'=g(x)$ with a closed $t$-sector.
Since $t>\pi/2$ and $P'\subset R$, the point $x'$
cannot be a vertex of $R$. Now we distinguish the cases according to the position of $x'\in R$.

Suppose first that $x'\in\bd R$.
Near $x'$, the rectangle is a half-plane, whereas $P'$ occupies
a sector of angle $t<\pi$.
Thus $Q'$ must occupy points arbitrarily close to $x'$.
Since $Q'$ is closed, $x'\in Q'$, and consequently
\[
x'\in P'\cap Q'\cap\bd R=E.
\]

Now suppose that $x'\in\inter R$.
Near $x'$, the piece $P'$ occupies a $t$-sector.
Since the pieces cover $R$ and have disjoint interiors,
closedness and Lemma~\ref{lem:F} imply that $Q'$ occupies the
complementary closed reflex sector.
Applying $h^{-1}$, we find that $Q$ coincides near
\[
y=h^{-1}(x')=T(x)
\]
with a closed reflex sector.

The point $y$ cannot lie on $\bd H$.
Indeed, at every boundary point the convex polygon $H$ lies on
one side of a supporting line, whereas a reflex sector cannot fit
locally on one side of a line through its apex.
Hence $y\in\inter H$.

Applying the same local complement argument inside $H$, we find
that $P$ occupies the complementary closed $t$-sector near $y$.
Thus $y$ is a full corner of $P$ of angle $t$, and
$y\in P\cap Q=\gamma$.

Interchanging $P,Q$ and $g,h$ gives the statement for $Q$,
with $T$ replaced by $T^{-1}$.
\end{proof}

\begin{proposition}\label{prop:discs}
The configuration $(P,Q,g,h,R)$ above does not exist.
\end{proposition}

\begin{proof}
\emph{Chains.} If a vertex $v$ of $H$ is not in $Q$, a small disc around $v$ misses the closed set $Q$, so $P$ coincides with $H$, hence with a closed $t$-sector, near $v$; that is, $v$ is a full corner of angle $t$ of $P$. Put $x_0=v$ and, as long as $g(x_k)\in\inter R$, put $x_{k+1}=T(x_k)$. By Lemma~\ref{lem:corner} every $x_k$ is a full corner of angle $t$ of $P$, $x_k=T^k(v)$, and $x_k\in\inter H$ for $k\ge1$. This is the \emph{$P$-chain} of $v$. For a vertex $w\notin P$ the \emph{$Q$-chain} is defined in the same way with $h$ and $T^{-1}$. Since at most two vertices lie in $P\cap Q=\gamma$, at least $n-2\ge3$ vertices start a chain.

(a) \emph{No repetition.} If $x_j=x_k$ with $j<k$, applying the isometry $T^{-j}$ gives $v=x_{k-j}$, but $v\in\bd H$ and $x_{k-j}\in\inter H$.

(b) \emph{Disjointness.} If the $P$-chains of two vertices $v\ne w$ share a point, then $T^j(v)=T^k(w)$ with, say, $j\le k$; then $v=T^{k-j}(w)$, so $k=j$ (otherwise $v\in\inter H$) and $v=w$, a contradiction. The same holds for $Q$-chains.


(c) \emph{Finiteness.
By Lemma~\ref{lem:iso}, choose $\varepsilon>0$ such that
$v=x_0$ is the only full corner of $P$ in $B(v,\varepsilon)$.
For any two points $x_j,x_k$ of the chain with $j<k$, the fact
that $T$ is an isometry gives
\[
|x_j-x_k|
=|v-T^{k-j}(v)|
=|v-x_{k-j}|
\ge\varepsilon.
\]
Here $x_{k-j}$ is a full corner of $P$ different from $v$ by (a).
Thus distinct points of the chain are at least $\varepsilon$ apart.
Since they all lie in the compact set $H$, the chain is finite.
The same argument applies to $Q$-chains.}

(d) \emph{Ends.} By (c) and Lemma~\ref{lem:corner}, each $P$-chain ends at a point $x_m$ with $g(x_m)\in E$, and each $Q$-chain ends at a point $y_m$ with $h(y_m)\in E$. Distinct $P$-chains end at distinct points by (b), so the images of their ends under $g$ are distinct points of $E$; likewise for $Q$-chains under $h$. The end $x_m$ of a $P$-chain and the end $y_m$ of a $Q$-chain cannot have the same image $e=g(x_m)=h(y_m)\in E$: $e$ is not a vertex of $R$, so near $e$ the set $R$ coincides with a closed half-plane $L$ bounded by a line through $e$, while $P'$ and $Q'$ coincide near $e$ with closed $t$-sectors $S_1,S_2\subset L$ at $e$ whose interiors are disjoint (Lemma~\ref{lem:F}); this forces $2t\le\pi$, contradicting $t>\pi/2$.

\emph{Count.} By (d), the number of chains is at most $|E|=2$, but it is at least $n-2\ge3$.
\end{proof}

\begin{proof}[Proof of Theorem~\ref{thm:main}]
Suppose $P,Q,g,h,R$ exist. If $\R^2\setminus P$ is disconnected, Lemma~\ref{lem:H} (with $K=H$, $K'=R$, both convex) gives $R=g(H)$, a regular $n$-gon, which is not a rectangle for $n\ge5$; the same holds if $\R^2\setminus Q$ is disconnected (exchange the pieces). Otherwise $P$ and $Q$ are closed Jordan domains by Lemma~\ref{lem:D}, and so are $g(P)$, $h(Q)$; this contradicts Proposition~\ref{prop:discs}.
\end{proof}

\section{Remarks}

\begin{remark}[Convex polygons]\label{rem:convex}
The same proof shows the following: \emph{if $K$ is a convex polygon with at least five vertices of interior angle strictly between $\pi/2$ and $\pi$, then no two pieces with locally connected boundaries forming a dissection of $K$ can be moved by isometries to form a dissection of a rectangle.} The proof changes as follows: a vertex $v$ of angle $t_v\in(\pi/2,\pi)$ not in $Q$ is a full corner of $P$ of angle $t_v$; Lemma~\ref{lem:iso} is stated for all angles in $(0,\pi)$; Lemma~\ref{lem:corner} applies to each angle $t\in(\pi/2,\pi)$ separately and the chain keeps its angle; at least $5-2=3$ chains start; a $P$-chain end of angle $t_1$ and a $Q$-chain end of angle $t_2$ cannot coincide because $t_1+t_2>\pi$. Lemma~\ref{lem:H} applies because $K$, having an obtuse angle, is not congruent to a rectangle. Vertices of angle at most $\pi/2$ are not used.
\end{remark}

\begin{remark}[Triangle and square]
The argument must fail for $n=3,4$, since $r(3)=2$ and $r(4)=1$. It fails at the first step of Lemma~\ref{lem:corner}, and also at step~(d) of the proof of Proposition~\ref{prop:discs}. For the equilateral triangle ($t=\pi/3$), cutting along an altitude and turning one half over gives a rectangle, and the $\pi/3$ corners go to corners of the rectangle, which Lemma~\ref{lem:corner} excludes only when $t>\pi/2$. For the square ($t=\pi/2$), a full corner fits a corner of the rectangle exactly. In addition, for $n=4$, the count $n-2\le2$ gives no contradiction. Similarly, a parallelogram with angles $\pi/3$ and $2\pi/3$ can be cut into two pieces that form a rectangle; it has only two obtuse vertices, so at most two chains start, and the count is consistent.
\end{remark}

\begin{remark}[What remains open]\label{rem:open}
(1) The exact value of $r(n)$ is unknown for $n\ge5$, $n\ne6$; for example $3\le r(5)\le4$. (2) Pieces whose interior is disconnected, such as two regions joined at a single point, are not covered: they are not pieces in the sense of Definition~\ref{def}(a). For pieces with polygonal boundaries this case is treated in \cite{Kish}. (3) Pieces whose boundaries are not locally connected (``wild'' cuts, for example the closure of a $\sin(1/x)$-type curve whose limit segment lies on an edge of $H$) are not covered. For them Lemma~\ref{lem:D} is not available, and neither is the control of $P\cap Q\cap\bd H$ given by Lemma~\ref{lem:arc}. Such a cut is neither an arc nor a simple closed curve, and the pieces it cuts out are excluded by Convention~\ref{conv}. For a square target the records \cite{DE26} (for $n=5$ and measurable pieces) and \cite{OMA26} (for $n\ge5$ and arbitrary sets) claim the two-piece statement without the restrictions in (2) and (3); for other rectangles they remain open, apart from the polygonal case of (2) treated in \cite{Kish}.
\end{remark}

\appendix
\section{Two standard facts}\label{app}

\begin{proof}[Proof of Lemma~\ref{lem:lc}]
Let $p\in Y$ and let $U$ be an open set containing $p$. For each $i$ with $p\in Y_i$, local connectedness of $Y_i$ gives a connected set $V_i\subset Y_i\cap U$ containing $Y_i\cap B(p,\delta_i)$ for some $\delta_i>0$; for $i$ with $p\notin Y_i$ choose $\delta_i$ with $B(p,\delta_i)\cap Y_i=\emptyset$. With $\delta=\min_i\delta_i$, the union of the sets $V_i$ with $p\in Y_i$ is connected (all of them contain $p$), lies in $U$, and contains $Y\cap B(p,\delta)$. Hence, if $O$ is open in $Y$ and $C$ is a component of $O$, every point of $C$ has a $Y$-neighbourhood contained in $C$; so components of open sets are open, which is local connectedness. Arcs and simple closed curves are closed and locally connected.
\end{proof}

For any $x \in \R^2$ and $A \subset \R^2$, we set
\[
d(x,A) = \inf \{ ||y-x|| : y \in A \},
\]
where $|| \cdot ||$ denotes Euclidean norm.

\begin{proof}[Proof of Lemma~\ref{lem:J}]
Suppose $A\cap B=K_1\cup K_2$ with $K_1,K_2$ disjoint, nonempty and closed. The function
\[u(z)=\frac{d(z,K_1)}{d(z,K_1)+d(z,K_2)}\]
is continuous on $\R^2$, equal to $0$ on $K_1$ and to $1$ on $K_2$. Define $F:D\to\T$ by $F=e^{i\pi u}$ on $A$ and $F=e^{-i\pi u}$ on $B$; on $A\cap B$ both formulas give $1$ (on $K_1$) or $-1$ (on $K_2$), so $F$ is continuous. The set $D$ is contractible and, being convex, locally path-connected, and a continuous map from such a space to $\T$ lifts through the covering map $\R\to\T$, $s\mapsto e^{2\pi is}$. Hence $F=e^{2\pi i\theta}$ for a continuous $\theta:D\to\R$. On $A$, $\theta-u/2$ is continuous and integer-valued, hence equal to a constant $k$; likewise, on $B$, $\theta+u/2$ is equal to a constant $m$. On $K_1$ this gives $k=m$, and on $K_2$ it gives $k+\frac12=m-\frac12$, a contradiction.
\end{proof}

\section*{Funding}
Gergely Kiss was supported by the Hungarian National Research, Development and Innovation Office, NKFI, STARTING 150576 grant.
Zsolt L\'angi was partially supported by the National Research, Development and Innovation Office, NKFI, K-147544 grant and the Project no.
2024-1.2.8-T\'ET-IPARI-CN-2025-00011, with the support provided by the Ministry of Innovation and Technology of Hungary from the National Research, Development and Innovation Fund.
Bal\'azs Pej\'o was supported by the J\'anos Bolyai Research Scholarship of the Hungarian Academy of Sciences (BO/00148/26).


\section*{Declaration of generative AI and AI-assisted technologies in the manuscript preparation process}

The main result was discovered by the third author with the help of Claude (Anthropic), whose original proof was heavily based on complex analysis. With the involvement of the first two authors, the results have been reproved using purely geometric/topological arguments and Torhorst's theorem (Theorem \ref{thm:Tor}). The authors take full responsibility for the correctness of the proof. 

\end{document}